\documentclass[11pt,reqno]{amsart}
\usepackage{amsmath,amssymb,amsthm}
\usepackage{geometry}
\usepackage{xcolor}
\usepackage[hidelinks,bookmarksnumbered]{hyperref}
\newif\ifshowchanges
\showchangestrue
\ifshowchanges
  \colorlet{revision}{blue}
  \colorlet{currentchange}{magenta}
\else
  \colorlet{revision}{black}
  \colorlet{currentchange}{black}
\fi

\hypersetup{pdftitle={The Willmore conjecture for 2-tori in the n-sphere},
  pdfauthor={Ruijie Ni and Peng Wang},pdfsubject={A weighted balance for the centre curve}}
\numberwithin{equation}{section}
\newtheorem{theorem}{Theorem}[section]
\newtheorem{proposition}[theorem]{Proposition}

\newtheorem{lemma}[theorem]{Lemma}
\theoremstyle{remark}
\newtheorem{remark}[theorem]{Remark}
\newtheorem{example}[theorem]{Example}
\newcommand{\R}{\mathbb R}
\newcommand{\Sph}{\mathbb{S}^n}
\allowdisplaybreaks[2]
\title[Willmore conjecture for $2$-tori in the $n$-sphere]{The Willmore conjecture for $2$-tori in the $n$-sphere}
\author{Ruijie  Ni}
\address{School of Mathematics and Statistics, Key Laboratory of Analytical Mathematics and Applications (Ministry of Education), FJKLAMA, Fujian Normal University, 350117 Fuzhou, P.R. China}
\email{345784487@qq.com}
\author{Peng Wang}
\address{School of Mathematics and Statistics, Key Laboratory of Analytical Mathematics and Applications (Ministry of Education), FJKLAMA, Fujian Normal University, 350117 Fuzhou, P.R. China} \email{pengwang@fjnu.edu.cn, netwangpeng@163.com}

\begin{document}
\begin{abstract}
We prove that every smoothly immersed $2$-torus in the unit sphere $\mathbb{S}^n$, $n\geq 3$, has Willmore energy at least $2\pi^2$, with equality if and only if it is M\"{o}bius congruent to the Clifford torus in a great $\mathbb{S}^3 \subset \mathbb{S}^n$.
The centres of the images of parallel closed geodesics of the flat torus form a closed curve. We choose a M\"obius transformation and a parameter on this curve such that its mean vanishes and its period satisfies a second condition involving the radii of the leaves and the Willmore energy. For every immersion $F$ balanced in this way, an identity for the second fundamental form and the Poincar\'e inequality on the parameter circle give $A(F)W(F)\geq4\pi^4$,  with equality precisely for the products of two round circles in a great $\mathbb S^{3}$ up to an isometry.

\end{abstract}
\maketitle

\section{Introduction}

Let $F: \Sigma \to\Sph$ be a smooth immersion of a closed surface, with second fundamental form $B$ in $\Sph$ and mean curvature vector $H=\tfrac12\operatorname{tr}B$.  The Willmore energy of $F$ is defined to be 
\[W(F)=\int_\Sigma(1+|H|^2)\,dA.\]
It is invariant under M\"obius transformations of $\Sph$ and plays an important  role in M\"obius geometry.  The Clifford torus $\mathbb S^1(\frac{1}{\sqrt2})\times\mathbb S^1(\frac{1}{\sqrt2})\subset\mathbb S^3$ has Willmore energy $2\pi^2$.  The Willmore conjecture for tori in $\Sph$ states that every smoothly immersed $2$-torus in the unit sphere $\Sph$, $n\geq 3$, has Willmore energy $W\geq 2\pi^2$,  with equality if and only if it is  M\"obius congruent to the  Clifford torus in  $\mathbb{S}^3 \subset \Sph$.

The study of bending energies goes back to the work of Poisson and Germain on elastic surfaces \cite{Germain,Poisson}. A related energy occurs in Helfrich's model for lipid membranes \cite{Helfrich}. See \cite{KMS} for a historical account. For the conformal geometry of the functional, see Blaschke and Thomsen \cite{Blaschke,Thomsen} and Bryant  \cite{BryantDuality,BryantConformal}. In 1965, Willmore posed the problem of minimizing the integral of the squared mean curvature among tori in $\mathbb R^3$ \cite{Willmore}.
Marques and Neves proved the conjecture for embedded surfaces of positive genus in $\mathbb S^3$ by the min-max theory of minimal surfaces \cite{MN}. See also their ICM lectures \cite{Marques,Neves} and survey \cite{MNsurvey}.
For a non-embedded immersion in $\mathbb S^n$, the multiplicity estimate of Li and Yau gives $W\geq8\pi$ \cite{LY}.

In this paper, we prove the Willmore conjecture for immersed tori in every finite dimension.
\begin{theorem}\label{thm:main}
Let $F$ be a smooth immersion from a $2$-torus into  $\Sph$, $n\geq3$. Then
\[ W(F)\geq 2\pi^2, \]
with {equality if and only if $F$ is} M\"obius congruent to the Clifford torus in $\mathbb S^3\subset \Sph$.
\end{theorem}
 
We write
\begin{equation}
    \label{eq:Tab}
    T_{a,b}:=\mathbb R^2/\Lambda_{a,b},~ \hbox{ with } \Lambda_{a,b}=2\pi\big(\mathbb Z(1,0)+\mathbb Z(a,b){\big)}.
\end{equation}
Up to conformal or anti-conformal equivalence, we may assume that $0\leq a\leq \frac12$, $b>0$, and $a^2+b^2\geq 1$. 
Li and Yau \cite{LY} introduced conformal area and proved the Willmore inequality for $b\leq 1$. Montiel and Ros \cite{MR} enlarged this region to include
$(a-\tfrac12)^2+(b-1)^2\leq\tfrac14$. For rectangular tori their results and those of Bryant \cite{Bryant} give
$V_c(T_{0,b})=\frac{4\pi^2 b}{1+b^2}$ when $1\leq b\leq\sqrt2$, and $ V_c(T_{0,b})\leq\frac{8\pi^2\sqrt{1+b^{-2}}}{3\sqrt3}$ when $b>\sqrt2$. Thus $V_c(T_{0,b})<2\pi^2$ for $b>1$. 

Weiner \cite{Wei} proved the nonnegativity of the second variation of $W$ at the Clifford torus.  For the second variation of Willmore submanifolds in spheres see \cite{GLW}. For each fixed $n\geq 3$, Ndiaye and Sch\"atzle \cite{NS}
proved that the product tori in Example~\ref{ex:product} minimize the
Willmore energy in their respective conformal classes
in $\mathbb S^n$ for $b\geq 1$ sufficiently close to $1$. Kuwert and Li proved that $\liminf W\geq8\pi$ along sequences of conformal tori whose conformal classes degenerate \cite[Theorem~5.2]{KL}. In $\mathbb R^3$ or $\mathbb S^3$ the inequality was established for tori of revolution \cite{LS}, canal tori \cite{HP} and antipodally invariant tori \cite{Ros}. See also Willmore \cite{WillmoreTubes} on tubes, Shiohama and Takagi \cite{ST} on surfaces with a constant principal curvature, Pinkall \cite{Pinkall} on Hopf tori, and L\"u and Wang \cite{LueWang} on Willmore surfaces foliated by circles. Babich and Bobenko \cite{BB} constructed Willmore tori from minimal surfaces in $\mathbb H^3$. For total mean curvatures, comparison surfaces and integral-geometric estimates see \cite{KuehnelPinkall,Kusner,Topping}, respectively. In arbitrary codimension, Chen \cite{Chen} and Li and Yau \cite{LY} proved the inequality for isometrically immersed flat tori, and Ammann \cite{Ammann} proved it under a smallness condition on $\|K_g\|_{L^p}A^{1-\frac{1}{p}}$ depending on the conformal class and $p>1$.
Following the index theorem of Urbano in $\mathbb S^3$ \cite{Urb}, Kusner and Wang \cite{KW} proved that a minimal torus
in $\mathbb S^4$ has Morse index at least six, with equality
only for the Clifford torus. Wang and Xie proved that a linearly full minimal torus in $\Sph$, ${n}\geq5$, has area strictly greater than $2\pi^2$ \cite{WX}. Lee and Yeon proved the conjecture for {closed oriented immersed} Lagrangian surfaces in $\mathbb C^2$ \cite{LeeYeon}. 

For the M\"obius geometry of surfaces and transformations of Willmore surfaces, see \cite{BPP,Hertrich,ma0,MaWang,WangMobius}. The duality theory of Bryant \cite{BryantDuality} and Ejiri \cite{Ejiri} plays an important role in the study of Willmore $2$-spheres. See also \cite{MaPeditWang,MaWangWang,Montiel,Musso} for classification results.

For the existence of minimizers of prescribed genus we refer to Simon \cite{Simon} and Bauer and Kuwert \cite{BauerKuwert}, and for the problem under symmetry assumptions to \cite{KLW}. For regularity, compactness and energy quantization see \cite{BernardRiviere,KL,KuwertSchaetzle,Riviere}. See also Rivi\`ere \cite{Riviere2} on variational principles for weak immersions, Kuwert and Scheuer \cite{KuwertScheuer} on the Willmore flow with small energy, and the survey \cite{LMR}.

\vspace{2mm}
In this paper, we reduce the Willmore inequality for $2$-tori to a geometric inequality for closed curves. Foliate the flat torus by parallel closed geodesics in the direction of a shortest lattice vector.  In \cite{HP}, for an embedded canal torus without umbilics in $\mathbb S^3$, Hertrich-Jeromin and Pinkall  choose a M\"obius transformation so that the curve of centres of the generating spheres has length $2\pi$.
They can then replace this curve by a great circle, keeping the spherical radius as a function of arc length. This gives a torus of revolution of no greater Willmore energy \cite{Hertrich}.
A general torus comes with no prescribed family of generating spheres. In the proof of Proposition~2.2 of \cite{MondinoRiviere}, Mondino and Rivi\`ere use the two families of parallel closed geodesics in the directions of the lattice generators. They apply the Fenchel-Borsuk inequality \cite{Borsuk,Fenchel} to the image of each geodesic, use the Cauchy--Schwarz inequality and integrate with respect to the transverse parameter to estimate the frame energy. For an immersed torus their frame energy is $W$ plus the energy of the tangential connection \cite[(1.9)]{MondinoRiviere}. 
Here we use only one family of geodesics in the flat torus. 

For a conformal immersion $F$ of $T_{a,b}$, let $x+iy$ be a complex coordinate, and let  $U(y)$ and $r(y)$ be the centre of mass and the root-mean-square radius of the image of the horizontal circle at height $y$ respectively, that is,
\[
 U(y)=\frac1{2\pi}\int_0^{2\pi} F(x,y)\,dx,\qquad
 r(y)^2=1-|U(y)|^2.
\]
 The use of circle averages is related to our proof of the non-existence of flat minimal Klein bottles in spheres \cite[Theorem 6.1]{NW}, where we integrated the Fourier expansion of the squared norm of the immersion along a circle. Here we retain the average of the immersion itself.   We balance the centre curve with a weight depending on the radii of the leaves. This gives a single estimate for all conformal moduli. The rectangular products $F_b$ in Example~\ref{ex:product} suggest the estimate we shall prove. The torus $F_b$ has  area  $A(F_b)=\frac{4\pi^2b}{1+b^2}$
and  Willmore energy $W(F_b)=\pi^2(b+b^{-1})$. So the product is $A(F_b)W(F_b)=4\pi^4$
for every $b\geq1$. This indicates the following inequality. 
\begin{theorem}\label{thm:product}
Let $F_0:T_{a,b}\to\Sph$ be a smooth conformal immersion, $n\geq3$.
\begin{enumerate}
    \item There exist a M\"obius transformation $\mathrm T$ of $\Sph$ and
a constant $\frac{1}{2}<c\leq1$ such that, for $F=\mathrm T\circ F_0$ and
$w_c=r^2/(1-c|U|^2)$, 
we have
\[
 \int_0^{2\pi b} w_c U\,dy=0,\qquad
 \int_0^{2\pi b} w_c\,dy
 =4(1-c)\int_0^{2\pi b}r^2\,dy+(2c-1)\frac{4\pi^3}{W(F_0)}.
\]
\item
For every such pair $(F,c)$, we have
\begin{equation}\label{eq:product}
 A(F)W(F_0)\ \geq\ 2\pi W(F_0)\int_0^{2\pi b}r(y)^2\,dy\ \geq\ 4\pi^4.
\end{equation}
Equality $A(F)W(F_0)=4\pi^4$ holds if and only if  $a=0$, $b\geq1$ and  $F$ is congruent to the homogeneous torus
 $F_b=\mathbb S^1(\frac{1}{\sqrt{1+b^2}})\times\mathbb S^1(\frac{b}{\sqrt{1+b^2}})\subset\mathbb S^{3}$  of Example~\ref{ex:product}. 
\end{enumerate}\end{theorem}

In the first version of this paper, we used different methods for different ranges of conformal moduli. The unified proof presented here arose from two observations made when revisiting our earlier argument. First, the geometric estimates for the centre curve and its weighted Dirichlet energy are independent of the balance condition, which is needed only when we apply the Poincar\'e inequality to the centre curve. We may therefore leave the choice of the balancing measure open until the energy estimates have been established and then choose it to suit their form. Second, a closer examination of our earlier estimate for the energy of the tangent Gauss map reveals that it implicitly contains a one-parameter family of inequalities. This freedom is made explicit by the Gauss equation; see \eqref{eq:sff} and \eqref{eq:mixed}. Keeping the parameter $c$ free allows us to combine the two energy estimates for the centre curve, one coming from the area of the immersion and the other from the energy of the tangent Gauss map, and suggests a natural parametrization $s$ of the centre curve. By choosing $c$ and the M\"obius transformation together, we can arrange that the centre curve has mean zero with respect to $s$ and at the same time control its period. These two observations lead to a single proof valid for all conformal moduli.

The same method also yields the sharp Willmore inequality for Klein bottles, as will be shown in a separate work  \cite{NWK}. It answers a conjecture of Hirsch-M\"ader-Baumdicker \cite{HM} and in particular the Klein bottle case of Kusner's question \cite{Kusner96}.

\vspace{2mm}

 In Section ~\ref{sec:geometry} we estimate the centre curve. Section~\ref{sec:product} balances the centre curve and proves Theorems \ref{thm:main} and \ref{thm:product}.

\section{The centre curve and its weighted energy }\label{sec:geometry}

\subsection{The curve of centres and the radius function}
 Throughout the paper, $\cdot$ denotes the Euclidean inner product.  Let $F:T_{a,b}\to\Sph\subset\R^{n+1}$ be a conformal immersion, with isothermal coordinates $(x,y)$ and
\[
 g=e^{2\omega}(dx^2+dy^2),\quad dA=e^{2\omega}\,dx\,dy,\quad
 |F_x|^2=|F_y|^2=e^{2\omega},\quad F_x\cdot F_y=0.
\]
The immersion $F$ has area
\begin{equation}\label{eq:area}
 A:=A(F)=\int_{T_{a,b}}e^{2\omega}\,dx\,dy.
\end{equation}
By $2\pi$-periodicity in $x$, any integrable function $h=h(x,y)$ on $T_{a,b}$ satisfies
\begin{equation}\label{eq:fundamental}
\int_{T_{a,b}}h(x,y)\,dx\,dy
 =\int_0^{2\pi b}\!\int_{\frac{ay}{b}}^{2\pi+\frac{ay}{b}}h(x,y)\,dx\,dy
 =\int_0^{2\pi b}\!\int_0^{2\pi}h(x,y)\,dx\,dy.
\end{equation}
In particular, by conformality, we have
\begin{equation}\label{eq:flat-integrals}
 \int_0^{2\pi b}\!\int_0^{2\pi}|F_x|^2\,dx\,dy
 =\int_0^{2\pi b}\!\int_0^{2\pi}|F_y|^2\,dx\,dy=A.
\end{equation}
Consider the horizontal circles $\{(x,y)\mid 0\leq x\leq2\pi\}$ at height $y$ in $T_{a,b}$, which form a foliation by shortest closed geodesics of the flat torus $T_{a,b}$. The centres of their images form a curve in $\R^{n+1}$ given by
 \begin{equation}
 U(y):=\frac1{2\pi}\int_0^{2\pi}F(x,y)\,dx.
\end{equation}
Using $'$ for $\partial_y$ when a function depends only on $y$, we have
\begin{equation}
\label{eq:U'}
 U'(y)=\frac1{2\pi}\int_0^{2\pi}F_y(x,y)\,dx.
\end{equation}
The  root-mean-square radius  of the image of the horizontal circle at height $y$ is defined as
\begin{equation}
    \label{eq:r}
    r(y):=\left(\frac1{2\pi}\int_0^{2\pi}|F(x,y)-U(y)|^2\,dx\right)^{1/2}.
\end{equation}
By the definition of $U$ we have
\[
 \int_0^{2\pi}(F-U)\,dx=0,\qquad
 \int_0^{2\pi}(F_y-U')\,dx=0.
\]

\subsection{Estimates of the centre curve and the radius function}

\begin{proposition}\label{prop:basic} Let $F:T_{a,b}\rightarrow \Sph$ be a conformal immersion.
\begin{enumerate}
    \item  The centre curve $U$ and the radius function $r$ are smooth and $2\pi b$-periodic, with $r>0$, and satisfy 
\begin{equation}\label{eq:radius-identity}
  |U(y)|^2+r(y)^2=1. 
\end{equation}
\item The following inequalities hold.
\begin{equation}\label{eq:basic}
  2\pi\int_0^{2\pi b}r^2\,dy\leq {A},
\end{equation}
\begin{equation}\label{eq:variance}
 A-2\pi\int_0^{2\pi b}|U'|^2\,dy
   =\int_{T_{a,b}}|F_y-U'|^2\,dx\,dy
   \,\geq\,2\pi\int_0^{2\pi b}|r'|^2\,dy.
\end{equation}
\item The $r^{-2}$-weighted Dirichlet energy of the centre curve satisfies
\begin{equation}\label{eq:gauss-bound}
 2\pi\int_0^{2\pi b}\frac{|U'|^2}{r^2}\,dy
 \leq\int_{T_{a,b}}|G_x|^2\,dx\,dy,
\end{equation}
where $G=e_1\wedge e_2$ is the oriented tangent Gauss map of $F$ with $e_1=e^{-\omega}F_x$ and $e_2=e^{-\omega}F_y$.
\end{enumerate}

\end{proposition}

 \begin{proof}
 (1) By definition, $r(y)^2=\frac1{2\pi}\int_0^{2\pi}|F(x,y)-U(y)|^2\,dx=1-|U(y)|^2$, which proves \eqref{eq:radius-identity}. Since $|(F(x,y)-U(y))_x|=|F_x|>0$ on each horizontal circle, $r(y)>0$. Since $F(x,y+2\pi b)=F(x-2\pi a,y)$, $U(y)$ and $r(y)$ are smooth and $2\pi b$-periodic.

(2) The Poincar\'e inequality in $x$ gives
\[
 r^2=\frac1{2\pi}\int_0^{2\pi}|F-U|^2\,dx
 \leq\frac1{2\pi}\int_0^{2\pi}|F_x|^2\,dx.
\]
Integrating in $y$ and using \eqref{eq:flat-integrals} give \eqref{eq:basic}.

Differentiating \eqref{eq:r} in $y$
and applying the Cauchy-Schwarz inequality, we get
\[
 (rr')^2
 =\left(\frac1{2\pi}\int_0^{2\pi}(F-U)\cdot(F_y-U')\,dx\right)^2
 \leq\frac{r^2}{2\pi}\int_0^{2\pi}|F_y-U'|^2\,dx,
\]
from which we get
$2\pi|r'|^2\leq\int_0^{2\pi}|F_y-U'|^2\,dx$.
By \eqref{eq:U'}, we have $\int_0^{2\pi}(F_y-U')\,dx=0$.
Hence
\[
 \frac1{2\pi}\int_0^{2\pi}|F_y|^2\,dx
 =|U'|^2+\frac1{2\pi}\int_0^{2\pi}|F_y-U'|^2\,dx
 \geq |U'|^2+|r'|^2.
\]
Integrating in $y$ and using \eqref{eq:flat-integrals} again give \eqref{eq:variance}.

(3)  
 We use the inner product on $\Lambda^2\R^{n+1}$ induced by the Euclidean metric. 
 For any constant vector $V\in\mathbb R^{n+1}$,
the definition of $G$ and the conformality of $F$ give
${F_y\cdot V=\langle G,F_x\wedge V\rangle}$.
Hence, by integration by parts in $x$, we obtain
\[
 U'\cdot V
 =\frac1{2\pi}\int_0^{2\pi}\langle G,F_x\wedge V\rangle\,dx
 =-\frac1{2\pi}\int_0^{2\pi}\langle G_x,(F-U)\wedge V\rangle\,dx.
\]
Taking the supremum over all unit vectors $V$ and applying Cauchy-Schwarz, we get
\[ |U'|^2=\sup_{|V|=1}|U'\cdot V|^2
 \leq\frac1{4\pi^2}\int_0^{2\pi}|F-U|^2\,dx\int_0^{2\pi}|G_x|^2\,dx
 =\frac{r^2}{2\pi}\int_0^{2\pi}|G_x|^2\,dx.
\]
Dividing by $r^2$ and integrating in $y$ gives \eqref{eq:gauss-bound}.
\end{proof}

\subsection{An identity for the second fundamental form}
To combine \eqref{eq:variance} and \eqref{eq:gauss-bound},
we seek a lower bound for $W(F)$ which is linear in $A$ and
$\int_{T_{a,b}}|G_x|^2\,dx\,dy$. Set $B_{ij}=B(e_i,e_j)$ with $e_1=e^{-\omega}F_x$ and $e_2=e^{-\omega}F_y$  as before. 
 We first recall the following rectangular products, which realize the sharp
bound of Li and Yau \cite[Proposition 2]{LY} for rectangular flat tori.

\begin{example}\label{ex:product}
On the rectangular torus $T_{0,b}$, $b\geq1$, consider the conformal immersion
\[
 F_b(x,y)=\frac{1}{\sqrt{1+b^2}}
 \bigl(\cos x,\sin x,b\cos\frac{y}{b},b\sin\frac{y}{b}\bigr)
 \in\mathbb S^3\subset\mathbb S^n.
\]
We have
$U(y)=\frac{b}{\sqrt{1+b^2}}(0,0,\cos\frac{y}{b},\sin\frac{y}{b})$ and
$r^2=\frac{1}{1+b^2}$.  
Since $(F_b)_y=U'$ and $|G_x|^2=\frac{|U'|^2}{r^2}=1$, equality holds
in both \eqref{eq:variance} and \eqref{eq:gauss-bound}. Moreover,
$A(F_b)=\frac{4\pi^2 b}{1+b^2}$, $\int_0^{2\pi b}\frac{|U'|^2}{r^2}\,dy=2\pi b$, $W(F_b)=\pi^2(b+b^{-1})$.
In particular, $A(F_b)W(F_b)=4\pi^4$ for every $b\geq1$.
\end{example}

Motivated by these rectangular products, we establish the following identity for the second fundamental form.

\begin{proposition}\label{prop:sff}
 Let $F:T_{a,b}\to\mathbb S^n$ be a conformal immersion. 
For $0\leq c\leq1$, we have
\begin{equation}\label{eq:sff}
\begin{aligned}
 &W(F)-c^2A-c(1-c)\int_{T_{a,b}}|G_x|^2\,dx\,dy\\
 &\qquad=\int_{T_{a,b}}\left(
 \frac14\bigl|(2c-1)B_{11}+B_{22}\bigr|^2
 +(1-c)^2|B_{12}|^2\right)dA .
\end{aligned}
\end{equation}
 In particular, the centre curve $U$ satisfies 
\begin{equation}\label{eq:mixed}
 2\pi c\int_0^{2\pi b}
 \left(c+\frac{1-c}{r^2}\right)|U'|^2\,dy
 +c^2\int_{T_{a,b}}|F_y-U'|^2\,dx\,dy\leq W(F).
\end{equation}
\end{proposition}

\begin{proof}
The Gauss formula of $F$ in $\mathbb R^{n+1}$ gives
$G_x=e^\omega\bigl((B_{11}-F)\wedge e_2+e_1\wedge B_{12}\bigr)$.
The two terms in parentheses are orthogonal and $B_{11}\perp F$. Hence
\[|G_x|^2\,dx\,dy=\bigl(1+|B_{11}|^2+|B_{12}|^2\bigr)\,dA.\]
Since $2H=B_{11}+B_{22}$, the Gauss equation reads
$K_g=1+\langle B_{11},B_{22}\rangle-|B_{12}|^2
    =1+|H|^2-|H-B_{11}|^2-|B_{12}|^2$. By Gauss--Bonnet, $\int_{T_{a,b}}K_g\,dA=0$. Thus
\[
 W(F)=\int_{T_{a,b}}(1+|H|^2)\,dA
     =\int_{T_{a,b}}\bigl(|H-B_{11}|^2+|B_{12}|^2\bigr)\,dA .
\]
So we have
\[W(F)=\int_{T_{a,b}}\Big(c+c|H|^2+(1-c)|H-B_{11}|^2+(1-c)|B_{12}|^2\Big)\,dA.\]
Together with
\[
\begin{aligned}
 c|H|^2+(1-c)|H-B_{11}|^2
 &=|H-(1-c)B_{11}|^2+c(1-c)|B_{11}|^2\\
 &=\tfrac14\bigl|(2c-1)B_{11}+B_{22}\bigr|^2+c(1-c)|B_{11}|^2,
\end{aligned}
\]
and \[c(1-c)|G_x|^2\,dx\,dy+c^2\,dA=\bigl(c+c(1-c)|B_{11}|^2+c(1-c)|B_{12}|^2\bigr)\,dA,\]
we get \eqref{eq:sff}.
 
To prove \eqref{eq:mixed}, we use the equality in \eqref{eq:variance}
to write
\[
 c^2A=2\pi c^2\int_0^{2\pi b}|U'|^2\,dy
       +c^2\int_{T_{a,b}}|F_y-U'|^2\,dx\,dy .
\]
Substituting this in \eqref{eq:sff} and using \eqref{eq:gauss-bound},
we obtain \eqref{eq:mixed} since $c(1-c)\geq0$.
\end{proof}

For $F_b$ in Example~\ref{ex:product}, the right hand side of
\eqref{eq:sff} vanishes precisely when $c=\frac{1+b^2}{2b^2}$.
These values of $c$ fill the interval $(\frac{1}{2},1]$ as $b$ varies
from $1$ to infinity.

\section{The product of the area and the Willmore energy under  balance}\label{sec:product}

\subsection{A balance for the centre curve}
We first show that, for each M\"obius transformation $\mathrm T$,
the second condition in Theorem~\ref{thm:product} uniquely determines
the parameter $c$.

Since the flat torus $T_{a,b}$ has first positive eigenvalue
$\frac{1}{b^2}$ and area $4\pi^2b$, the estimate of Li and
Yau~\cite[Lemma~2]{LY} gives $
W:=W(F_0)\geq\frac{2\pi^2}{b}$. In particular,
\begin{equation}\label{eq:flat-bound}
 \frac{4\pi^3}{W}\leq 2\pi b.
\end{equation}

For $\frac{1}{2}\leq c\leq 1$, let
\begin{equation}
    \label{eq:wc}    
w_c:=\frac{r^2}{1-c|U|^2}.
\end{equation}
As we shall see in Subsection~\ref{subsection proof}, it suffices to choose
$\int_0^{2\pi b}w_c\,dy$ between
$2\int_0^{2\pi b}r^2\,dy$ and $\frac{4\pi^3}{W}$.
We achieve this by linear interpolation.

\begin{lemma}\label{lem:joint} Let $F_0:T_{a,b}\rightarrow \Sph$ be a conformal immersion.
For every M\"obius transformation $\mathrm  T$ of $\mathbb{S}^n$, set $F=\mathrm  T\circ F_0$ and let $U$ and $r$ be the centre curve and radius function of $F$. Then there exists a unique $c_0\in(\frac{1}{2},1]$ such that
\begin{equation}\label{eq:joint}
\int_0^{2\pi b}w_{c_0}\,dy
=4(1-c_0)\int_0^{2\pi b}r^2\,dy
+(2c_0-1)\frac{4\pi^3}{W}.
\end{equation}
Moreover, $c_0$ depends continuously on $\mathrm T$.
\end{lemma}

\begin{proof}
Fix $\mathrm T$ and, for $c\in(\frac{1}{2},1]$, define
\[
f(c):=\frac{1}{2c-1}
\left(
\int_0^{2\pi b}w_c\,dy
-4(1-c)\int_0^{2\pi b}r^2\,dy
\right)-\frac{4\pi^3}{W}.
\]
Since
\[
\begin{aligned}
\lim_{c\to\frac12^+}(2c-1)f(c)
=\int_0^{2\pi b}
\left(\frac{2r^2}{1+r^2}-2r^2\right)dy=-\int_0^{2\pi b}\frac{2r^4}{1+r^2}\,dy<0,
\end{aligned}
\]
we have $
\lim_{c\to\frac12^+}f(c)=-\infty$.

At $c=1$, we obtain from \eqref{eq:flat-bound} that
\[
f(1)=2\pi b-\frac{4\pi^3}{W}\geq0.
\]
Differentiating $f$ with respect to $c$ and using
$r^2+|U|^2=1$, we obtain
\[
f'(c)=\frac{1}{(2c-1)^2}
\int_0^{2\pi b}
\frac{r^2\big[(1-2c|U|^2)^2+r^2\big]}
{(1-c|U|^2)^2}\,dy>0,~~c\in(\frac{1}{2},1].
\]
Hence there exists a unique $c_0\in(\frac{1}{2},1]$ such that
$f(c_0)=0$.

Since $r>0$, $f$ is smooth in $(\mathrm T,c)$ in a
neighborhood of each zero, including those with $c=1$.
As $f'(c)>0$, the implicit function theorem implies that
the unique zero depends smoothly on $\mathrm T$.
\end{proof}

We now turn to the first condition in Theorem~1.2.
With $c$ determined by Lemma~3.1, the measure $w_c\,dy$
depends on the M\"obius transformation $\mathrm T$ through
both $r$ and $c$. We therefore give a form of the balancing
argument of Hersch~\cite{Hersch} and Li and Yau~\cite[p.~274, (2.4)]{LY}
that allows for this dependence.

For $p\in\R^{n+1}$, $|p|<1$, put
\begin{equation}\label{eq:mobius}
 \mathrm T_p(X)=p+(1-|p|^2)\frac{X+p}{|X+p|^2},\qquad X\in\Sph.
\end{equation}
This is a M\"obius transformation of $\Sph$ with inverse $\mathrm T_{-p}$.
We write $U_p$ and $r_p$ for the centre curve and the radius function
of $\mathrm T_p\circ F_0$, respectively.
For further details, see~\cite{BryantConformal,Hertrich,LY,MN,MR}.

\begin{lemma}\label{lem:balance}
Let $w(p,y)>0$ be a continuous function in $(p,y)$ for $|p|<1$ and $2\pi b$-periodic in $y$.
There exists a $p_0$ with $|p_0|<1$ such that
\[
 \int_0^{2\pi b}w(p_0,y)U_{p_0}(y)\,dy=0.
\]
\end{lemma}

\begin{proof}
Let $\mathbb{B}^{n+1}=\{p\in\mathbb{R}^{n+1}:|p|<1\}$ and consider
the map $\Phi:\mathbb{B}^{n+1}\to\mathbb{R}^{n+1}$ defined by
\[
\Phi(p):=\frac{1}{\widetilde{w}_0}
\left({\displaystyle\int_0^{2\pi b}w(p,y)U_p(y)\,dy}\right)
, ~\hbox{ with }\widetilde{w}_0(p):={\displaystyle\int_0^{2\pi b}w(p,y)\,dy}.
\]
Since $w(p,y)$ and $U_p(y)$ are continuous in $(p,y)$ and
$w(p,y)>0$, $\Phi$ is continuous on $\mathbb{B}^{n+1}$.
Thus, it suffices to show that there exists a
$p_0\in\mathbb{B}^{n+1}$ such that $\Phi(p_0)=0$.

We first show that $\Phi$ extends continuously to the closed unit
ball and restricts to the identity on its boundary $\mathbb{S}^n$.
To this end, fix $q\in\mathbb{S}^n$. We have
\[
\begin{aligned}
|\Phi(p)-q|
&=\frac{1}{\widetilde{w}_0}\left|
\displaystyle\int_0^{2\pi b}
w(p,y)(U_p(y)-q)\,dy
\right|\\
&\leq
\frac{1}{\widetilde{w}_0}\int_0^{2\pi b}
w(p,y)|U_p(y)-q|\,dy
\leq\max_{0\leq y\leq 2\pi b}|U_p(y)-q|.
\end{aligned}
\]

We now show that
\begin{equation}\label{eq-lim-U}
   \lim_{p\to q}\max_{0\leq y\leq 2\pi b}|U_p(y)-q|=0. 
\end{equation}
Suppose otherwise. Then there exist $\varepsilon>0$ and sequences
$p_j\to q$ and $y_j\in[0,2\pi b]$ such that
\[
|U_{p_j}(y_j)-q|\geq\varepsilon.
\]
Passing to a subsequence, we may assume that $y_j\to y_0$
for some $y_0\in[0,2\pi b]$.

For fixed $y_0$, since $\gamma:x\mapsto F_0(x,y_0)$ is an
immersion of $\mathbb{S}^1$ into $\mathbb{S}^n$, the set $
\gamma^{-1}(\{-q\})
=\{x\in\mathbb{S}^1:F_0(x,y_0)=-q\}$ is finite. For $x\notin\gamma^{-1}(\{-q\})$, we have
\[
F_0(x,y_j)+p_j\longrightarrow F_0(x,y_0)+q\neq0
\qquad\text{as }j\to\infty.
\]
It follows from \eqref{eq:mobius} that
\[
T_{p_j}(F_0(x,y_j))
=p_j+(1-|p_j|^2)
\frac{F_0(x,y_j)+p_j}{|F_0(x,y_j)+p_j|^2}
\longrightarrow q
\qquad\text{for a.e. }x\in\mathbb{S}^1.
\]
Since $|T_{p_j}(F_0(x,y_j))|=1$, the Lebesgue dominated
convergence theorem gives
\[
\left|U_{p_j}(y_j)-q\right|
\leq\frac{1}{2\pi}\int_0^{2\pi}\left|T_{p_j}(F_0(x,y_j))-q\right|\,dx\rightarrow0,
\]
when $j\rightarrow\infty$, that is, $U_{p_j}(y_j)\rightarrow q$, a contradiction to our assumption. Hence \eqref{eq-lim-U} holds.

Thus, for every $q\in\mathbb{S}^n$, we have
$\lim_{p\to q}\Phi(p)=q$. We may therefore extend $\Phi$
continuously to $\overline{\mathbb{B}^{n+1}}$ by setting
$\Phi(q)=q$ for $q\in\mathbb{S}^n$. 

Now, suppose that $\Phi(p)\neq0$ for all $p\in\mathbb{B}^{n+1}$.
Then we have
$\Phi(p)\neq0$ for all $p\in\overline{\mathbb{B}^{n+1}}$.
The map $
R(p):=-\frac{\Phi(p)}{|\Phi(p)|}$ is continuous and satisfies $|R|=1$. By Brouwer's fixed point theorem, there exists a
$p_*\in\overline{\mathbb{B}^{n+1}}$ such that $
R(p_*)=p_*$.
Hence $1=|R(p_*)|
=\left|-\frac{\Phi(p_*)}{|\Phi(p_*)|}\right|
=|p_*|.$
Thus $p_*\in\mathbb{S}^n$. Since $\Phi$ restricts to the
identity on the boundary, we have $-p_*=p_*$, which implies
$p_*=0$, contradicting $|p_*|=1$. Therefore, there exists a $p_0\in\mathbb{B}^{n+1}$ such that
$\Phi(p_0)=0$.
\end{proof}

\subsection{The product of the area and the Willmore energy}\label{subsection proof}

\begin{proof}[Proof of Theorem~\ref{thm:product}]
By Lemma~\ref{lem:joint}, the function $$w(p,y):=\frac{r_p(y)^2}{1-c_0(\mathrm T_p)|U_p(y)|^2}>0$$ is continuous in $(p,y)$ and $2\pi b$-periodic in $y$. Applying Lemma \ref{lem:balance} to this weight, we obtain $p_0\in\mathbb B^{n+1}$ such that the pair $\left(\mathrm T_{p_0}\circ F_0,c_0(\mathrm{T}_{p_0})\right)$ satisfies both conditions in Theorem \ref{thm:product}. This proves existence. Fix any such pair $(F,c)$.
 Introduce a new coordinate function $s$ to be 
\begin{equation}
    \label{eq:s}
    s:=s(y)=\int_0^{y} w_c(\tilde y)\,d\tilde{y}.
\end{equation}
Then we have 
\[\frac{ds}{dy}=w_c,\quad L_c:=s(2\pi b)=\int_0^{2\pi b}w_c\,dy. \]
For the following estimate we need only
$\frac12\leq c\leq 1$ and the first balance condition, which gives
\[
 \int_0^{L_c} U\,ds=\int_0^{2\pi b}w_c U\,dy=0.
\]
Since $w_c=\frac{r^2}{1-c|U|^2}$, we have $w_c-r^2=cw_c|U|^2$ and $\frac{1}{w_c}=c+\frac{1-c}{r^2}$. Taking these into account and applying the Poincar\'e inequality on the circle of length $L_c$, we obtain
\begin{equation}\label{eq:circle}
\begin{aligned}
\frac{8\pi^3} {L_c^2}\int_0^{2\pi b}(w_c-r^2)\,dy
 &=\frac{8\pi^3c}{L_c^2}\int_0^{L_c}|U|^2\,ds\\
 &\leq 2\pi c\int_0^{L_c}\left|\frac{dU}{ds}\right|^2ds=2\pi c\int_0^{2\pi b}\left(c+\frac{1-c}{r^2}\right)|U'|^2\,dy\\
 &\leq W-c^2\int_{T_{a,b}}|F_y-U'|^2\,dx\,dy.
\end{aligned}
\end{equation}
 The last inequality comes from  \eqref{eq:mixed}.
Since 
\[AW-4\pi^4
 =W\left(A-2\pi\int_0^{2\pi b}r^2\,dy\right)+2\pi W\int_0^{2\pi b}r^2\,dy-4\pi^4,\]
it follows from \eqref{eq:basic} that it remains to show that
$2\pi W\int_0^{2\pi b}r^2\,dy\geq 4\pi^4$.
By \eqref{eq:joint}, the period $L_c$ lies between $2\int_0^{2\pi b}r^2\,dy$ and $\frac{4\pi^3}{W}$. Hence
\begin{equation}\label{ineq-conv}
  \left(2\int_0^{2\pi b}r^2\,dy-L_c\right)
\left(L_c-\frac{4\pi^3}{W}\right)\geq0.
\end{equation}
To make use of this fact, we write $2(w_c-r^2)=w_c-(2r^2-w_c)$ and apply \eqref{eq:circle} only to
$\pi W\int_0^{2\pi b}w_c\,dy=\pi W L_c$. This gives
\[
 \pi W L_c
 \geq \frac{8\pi^4}{L_c}
       \int_0^{2\pi b}(w_c-r^2)\,dy
 =4\pi^4-\frac{4\pi^4}{L_c}
       \int_0^{2\pi b}(2r^2-w_c)\,dy.
\]
 By \eqref{eq:circle} and \eqref{ineq-conv}, we obtain
\begin{equation*}
\begin{aligned}
 2\pi W\int_0^{2\pi b}r^2\,dy-4\pi^4&=\pi L_c
 \left(W-\frac{8\pi^3}{L_c^2}\int_0^{2\pi b}(w_c-r^2)\,dy\right)\\
&\qquad +\frac{\pi W}{L_c}
 \left(2\int_0^{2\pi b}r^2\,dy-L_c\right)
 \left(L_c-\frac{4\pi^3}{W}\right)\\
 &\geq0.\\
\end{aligned}
\end{equation*}
This proves \eqref{eq:product}.

We now consider the equality case, that is, $AW=4\pi^4$. By \eqref{eq:product} and \eqref{eq:joint}, we have
\[
 A=2\pi\int_0^{2\pi b}r^2\,dy,\qquad
 L_c=\int_0^{2\pi b}w_c\,dy=2\int_0^{2\pi b}r^2\,dy=\frac{4\pi^3}{W}.
\]
Thus the left hand side of \eqref{eq:circle} equals $W$.
Both inequalities in \eqref{eq:circle}
are equalities. As $c^2>0$ throughout $(\frac{1}{2},1]$, we obtain
\begin{equation}\label{eq:rigid}
 \int_{T_{a,b}}|F_y-U'|^2\,dx\,dy=0,\qquad
 \int_0^{L_c}\left|\frac{dU}{ds}\right|^2ds
 =\frac{4\pi^2}{L_c^2}
 \int_0^{L_c}|U|^2\,ds.
\end{equation}
By continuity $F_y=U'$ everywhere. Hence $F-U$ is independent of $y$
on the universal cover. It follows from \eqref{eq:r} that $r$ is constant, and hence so is $w_c$. Consequently, 
$s(y)=w_c y$ and $\frac{2\pi s(y)}{L_c}=\frac{y}{b}$. Equality in the Poincar\'e inequality in $s$ gives
$U(y)=A_1\cos\left(\frac{y}{b}\right)+A_2\sin\left(\frac{y}{b}\right)$
for some constant vectors $A_1,A_2\in\mathbb R^{n+1}$. Since $A=2\pi\int_0^{2\pi b}r^2\,dy$, equality holds also in the Poincar\'e inequality
in $x$ for $F-U$. Thus there exist constant vectors $C_1,C_2\in\mathbb R^{n+1}$ such that
$F(x,y)=C_1\cos x+C_2\sin x
         +A_1\cos\left(\frac{y}{b}\right)+A_2\sin\left(\frac{y}{b}\right)$.
Thus, $F$ is congruent to the embedding $F_b$ of Example~\ref{ex:product}.

Conversely, equality holds  immediately by Example \ref{ex:product}.
\end{proof}

\begin{proof}[Proof of Theorem~\ref{thm:main}]
Write $F_0$ for the given immersion in the conformal coordinates of \eqref{eq:Tab}.
For the balanced immersion $F$ in Theorem~\ref{thm:product} we have
$W(F_0)^2\geq A(F)W(F_0)\geq 4\pi^4$.
If $W(F_0)=2\pi^2$, then $F$ is a rectangular product and
$\pi^2(b+b^{-1})=2\pi^2$ by Example~\ref{ex:product}. Hence $b=1$
and $F$ is congruent to the Clifford torus.
\end{proof}

\begin{remark}\label{rem:period}\
\begin{enumerate}
\item Although $c$ is uniquely determined by the immersion, a M\"obius orbit
may contain balanced immersions of different areas.
For $b>2$, take $F_b$ as in Example~\ref{ex:product}, one can show it has a second balanced position for a fixed choice of horizontal
circles.

\item The same family shows that \eqref{eq:product} can fail without balance. Let $e=(0,0,1,0,\ldots,0)$ and $F_t=T_{te}\circ F_b$. Since $-e\notin F_b(T_{0,b})$, it follows from \eqref{eq:mobius} that $F_t\to e$ in $C^1$ as $t\to1^-$. Thus no positive weight gives zero mean for $t$ close to $1$. Moreover, $A(F_t)\to0$, whereas $W(F_t)=W(F_b)$ by M\"obius invariance. Hence $A(F_t)W(F_t)\rightarrow0$.

\end{enumerate}
 \end{remark}
 
\section*{AI use declaration}  

The authors made extensive use of ChatGPT (GPT-6, GPT-6.1, GPT-6.2 and GPT-6.3) in developing this work. The research was led by the authors and built on their earlier work on Willmore problems using distance functions and circle averages for Klein bottles \cite{NW}. AI assisted in mathematical exploration, the development and testing of estimates and proof strategies, the search for counterexamples and gaps in the arguments, and language editing. The exploratory approaches included Simon's inversion identity, Fourier methods, systolic estimates and curve-based geometric methods.

With AI assistance, the authors developed the centre-curve framework and energy estimates of the first version of this paper. In seeking a simpler proof, the authors recognised the essential role of balancing. ChatGPT (GPT-6.3) suggested the specific simplification adopted here, which led to Proposition~2.3 and the key identity \eqref{eq:sff}. AI also assisted in developing and checking the geometric estimates in Section~\ref{sec:geometry} and the balancing arguments and integral estimates in Section~\ref{sec:product}. The authors supplied the missing arguments, corrected and refined the proofs, and rewrote the proofs in both sections in their present form. The authors take full responsibility for the final manuscript.

\section*{Acknowledgement}
  PW is grateful to Professors Rob Kusner, Ying L\"u, Xiang Ma, Franz Pedit, Changping Wang and Zhenxiao Xie for valuable discussions on this topic. We are grateful to Yuetong Zhang for kindly informing us that a shorter proof was possible. This prompted us to revisit our earlier proof. PW is supported by NSFC (No. 12371052) and the Natural Science Foundation of Fujian Province of China (No. 2026J002028).

\linespread{1.0}\selectfont

\end{document}